\documentclass[11pt]{article}
\usepackage{amsmath,amssymb,amsthm,geometry}
\newtheorem{theorem}{Theorem}[section]
\newtheorem{proposition}[theorem]{Proposition}
\newtheorem{lemma}[theorem]{Lemma}

\newtheorem{corollary}[theorem]{Corollary}
\theoremstyle{definition}

\newtheorem{remark}[theorem]{Remark}

\newcommand{\R}{\mathbb{R}}
\newcommand{\C}{\mathbb{C}}
\newcommand{\Dol}{\mathrm{Dol}}
\newcommand{\hatH}{\widehat{H}}
\newcommand{\tildeH}{\widetilde{H}}

\newcommand{\im}{\operatorname{im}}
\newcommand{\supp}{\operatorname{supp}}

\title{Refined Dolbeault Cohomology and an Integrability Criterion for Almost Complex Four-Manifolds}
\author{Qiang Tan\thanks{Email: tanqiang@ujs.edu.cn.}
\and Zuyi Zhang}
\date{}

\begin{document}
\maketitle

\begin{abstract}
Let \((X,J)\) be a compact connected almost complex four-manifold.
We study the modified cohomology group \(\hatH^{0,1}(X,J)\) introduced
by Lin and the natural complex-linear map
\[
I:\overline{\tildeH_{\Dol}^{1,0}}\longrightarrow\hatH^{0,1},
\qquad I([\bar\alpha])=[\bar\alpha],
\]
where \(\tildeH_{\Dol}^{1,0}\) is the refined Dolbeault cohomology and
\(\overline{\tildeH_{\Dol}^{1,0}}\) is its conjugate complex vector space.
We prove that \(I\) is injective and that
\[
\dim_{\C}\hatH^{0,1}(X,J)<\infty
\quad\Longleftrightarrow\quad
J\ \text{is integrable}.
\]
In particular, \(\hatH^{0,1}\) is infinite-dimensional when the
Nijenhuis tensor \(N_J\) is nonzero. We further show that the following
are equivalent: (i)~\(I\) is surjective; (ii)~the finite-dimensional
equality \(\tilde h^{1,0}=\hat h^{0,1}<\infty\); (iii)~every
\(d\)-exact real \((1,1)\)-form is \(2i\partial\bar\partial\)-exact;
(iv)~\(J\) is integrable and \((X,J)\) admits a compatible K\"{a}hler metric.
Under any of these conditions a \(J\)-taming symplectic form is
constructed explicitly by correcting a Gauduchon fundamental form by a
closed \(J\)-anti-invariant two-form.
Finally, motivated by the results of Draghici and Zhang,
 we formulate an obstruction
to completing a Hermitian fundamental form to a taming
symplectic form, which does not require integrability.
\end{abstract}

\vskip 6pt

\noindent {{\bf AMS Classification (2020):}  53C15, 53C55, 53D35, 32Q60.}\\


\section{Introduction}

Let \((X,J)\) be a compact almost complex four-manifold. The exterior derivative splits as
\[
d=\mu+\partial+\bar\partial+\bar\mu,
\]
where \(\mu,\bar\mu\) are zero-order operators determined by the Nijenhuis tensor \(N_J\).
Because of these extra components, the standard Dolbeault complex is not available in general.
To overcome this obstruction, one can restrict the complex to a refined subspace where the zero order terms vanish.
This leads to the refined Dolbeault cohomology \(\tilde{H}_{\Dol}^{p,q}\), which was recently introduced and systematically studied by Lin in \cite{Lin}.
Following Lin, one restricts to the refined subspace
\begin{equation}\label{}
\mathcal A_{\Dol}^{p,q}(X)
=\ker\mu\cap\ker\bar\mu\cap\ker\big((\bar\partial+\mu)\bar\partial\big)\cap\Omega_J^{p,q}(X),
\end{equation}
and defines
\begin{equation}\label{}
  \tildeH_{\Dol}^{p,q}(X,J)
=\frac{\ker\bar\partial\cap\mathcal A_{\Dol}^{p,q}}
{\bar\partial(\mathcal A_{\Dol}^{p,q-1})}.
\end{equation}
Write \(\tilde h^{p,q}=\dim_{\C}\tildeH_{\Dol}^{p,q}\).
This refinement is related to the Dolbeault cohomology for almost complex manifolds introduced by Cirici and Wilson \cite{CiriciWilson1}.

Motivated by the classical characterization of compact K\"{a}hler surfaces \cite{Buchdahl,Lamari},
 Lin \cite{Lin} proposed a Kodaira-type criterion in terms of refined Hodge numbers.
 He claims that the equality of the refined Hodge numbers \(\tilde{h}^{1,0} = \tilde{h}^{0,1}\) implies the existence of a symplectic structure (cf. \cite[Theorem 1.1]{Lin}).
 When $J$ is integrable, this is the classical Kodaira conjecture for compact complex surfaces \cite{Kodaira}.

 Finite-dimensionality of almost-complex Dolbeault cohomology is closely
related to integrability. Coelho, Placini and Stelzig \cite{CPS} proved
that the Cirici-Wilson Dolbeault cohomology \cite{CiriciWilson1} of a compact
almost complex four-manifold is finite-dimensional precisely when the
almost complex structure is integrable. We investigate a
modified cohomology group \(\hatH^{0,1}\) introduced by Lin \cite[Definition 3.6]{Lin}.
We prove that this cohomology group is
infinite-dimensional whenever the Nijenhuis tensor is nonzero. Thus our
finite-dimensionality theorem is not a consequence of the
finite-dimensionality of the Cirici-Wilson Dolbeault cohomology, which is in general lager than \(\hatH^{0,1}\), but follows from a different
global construction.

In this paper we investigate the natural map
\[
I:\overline{\tildeH_{\Dol}^{1,0}}\longrightarrow \hatH^{0,1},
\qquad I([\bar\alpha])=[\bar\alpha],
\]
where \(\overline{\tildeH_{\Dol}^{1,0}}\) denotes the conjugate complex vector space. This map is complex-linear and injective. If \(\tilde h^{1,0}=\hat h^{0,1}<\infty\), then \(I\) is an isomorphism.

We prove the following facts.

\begin{enumerate}
\item Finite-dimensionality of \(\hatH^{0,1}\) characterizes integrability:
\[
\dim_{\C}\hatH^{0,1}(X,J)<\infty
\quad\Longleftrightarrow\quad
N_J=0.
\]
\item The following conditions are equivalent:
\[
\begin{array}{l}
I\ \text{is surjective};\\
\tilde h^{1,0}=\hat h^{0,1}<\infty;\\
\text{every exact real }(1,1)\text{-form is }2i\partial\bar\partial\text{-exact};\\
(X,J)\ \text{admits a compatible K\"{a}hler metric}.
\end{array}
\]
\item For a fixed \(J\)-Hermitian fundamental form \(F\), there exists a real \(J\)-anti-invariant two-form \(\tau\) with \(d(F+\tau)=0\)  if and only if
\[
\int_XF\wedge\eta=0
\]
for every exact real \((1,1)\)-form \(\eta\). This criterion does not force integrability.
\end{enumerate}

 The last item gives an obstruction criterion applicable to  nonintegrable almost complex structures on almost complex four-manifolds.
 For general background on taming and compatible symplectic forms for almost complex four-manifolds, we refer to \cite{HindMedoriTomassini}.

\section{Preliminaries}

Let \((X,J)\) be an almost complex manifold. For \(x\in X\),
\[
T_xX\otimes_{\R}\C=T_x^{1,0}\oplus T_x^{0,1},
\]
where \(T_x^{1,0}\) and \(T_x^{0,1}\) are the eigenspaces of \(J\) with eigenvalues \(\sqrt{-1}\) and \(-\sqrt{-1}\). Similarly,
\[
T_x^*X\otimes_{\R}\C=\Lambda_J^{1,0}\oplus\Lambda_J^{0,1},
\]
and we set
\[
\Lambda_J^{p,q}=\Lambda^p\Lambda_J^{1,0}\otimes\Lambda^q\Lambda_J^{0,1},
\qquad
\Omega_J^{p,q}(X)=C^\infty(X,\Lambda_J^{p,q}).
\]
The Nijenhuis tensor is
\begin{equation}\label{}
N_J(u,v)=[Ju,Jv]-[u,v]-J[Ju,v]-J[u,Jv].
\end{equation}
By the Newlander--Nirenberg theorem, \(J\) is integrable if and only if \(N_J=0\) (cf. \cite{NijenhuisWoolf,NN}).

On an almost complex manifold, the exterior derivative decomposes into four components
\[
d=\mu+\partial+\bar\partial+\bar\mu,
\]
with bidegrees
\[
|\mu|=(2,-1),\qquad |\partial|=(1,0),\qquad
|\bar\partial|=(0,1),\qquad |\bar\mu|=(-1,2).
\]
A fundamental identity is
\[
\mu+\bar{\mu}=-\frac{1}{4}(N_J\otimes \mathrm{Id}_{\C})^{*},
\]
extended over all forms as a derivation (cf. \cite{CiriciWilson}).
The operators \(\mu,\bar\mu\) vanish when \(J\) is integrable. Expanding \(d^2=0\) gives
\[
\mu^2=0,\qquad \mu\partial+\partial\mu=0,
\]
\[
\partial^2+\mu\bar\partial+\bar\partial\mu=0,
\qquad
\partial\bar\partial+\bar\partial\partial+\mu\bar\mu+\bar\mu\mu=0,
\]
together with their conjugates.

For an almost complex structure, \(\bar\partial\) alone does not necessarily square to zero on all of \(\Omega_J^{p,q}(X)\), because of the \(\mu\)-component.
We restrict our attention to forms on which this obstruction vanishes.
Therefore, Lin \cite[Definition 3.4]{Lin} define
\[
\mathcal A_{\Dol}^{p,q}(X)
=\ker\mu\cap\ker\bar\mu\cap\ker\big((\bar\partial+\mu)\bar\partial\big)\cap\Omega_J^{p,q}(X).
\]

\begin{lemma}\label{lem:quotient}
The subspace \(\mathcal A_{\Dol}^{p,q}(X)\) is stable under \(\bar\partial\), that is
\[
\bar\partial\big(\mathcal A_{\Dol}^{p,q}(X)\big)
\subset \mathcal A_{\Dol}^{p,q+1}(X).
\]
Hence the refined quotient  \cite[Definition 3.4]{Lin}
\[
\tildeH_{\Dol}^{p,q}(X,J)
=\frac{\ker\bar\partial\cap\mathcal A_{\Dol}^{p,q}}
{\bar\partial(\mathcal A_{\Dol}^{p,q-1})}
\]
is well-defined.
\end{lemma}

\begin{proof}
Let \(\eta\in\mathcal A_{\Dol}^{p,q}(X)\). By definition,
\[
(\bar\partial+\mu)\bar\partial\eta=0.
\]
The two summands have different bidegrees, so
\[
\bar\partial^2\eta=0,\qquad \mu\bar\partial\eta=0.
\]
Also \(\bar\mu\eta=0\). From the conjugate of \(\mu\partial+\partial\mu=0\),
\[
\bar\mu\bar\partial+\bar\partial\bar\mu=0,
\]
we get
\[
\bar\mu\bar\partial\eta=-\bar\partial\bar\mu\eta=0.
\]
Finally,
\[
(\bar\partial+\mu)\bar\partial(\bar\partial\eta)
=\bar\partial^3\eta+\mu\bar\partial^2\eta=0.
\]
Thus \(\bar\partial\eta\in\mathcal A_{\Dol}^{p,q+1}(X)\).
\end{proof}

For a \((1,0)\)-form \(\alpha\), one has \(\mu\alpha=0\) automatically. For a \((0,1)\)-form \(\beta\), one has \(\bar\mu\beta=0\) automatically. On a four-manifold, \(\tildeH_{\Dol}^{1,0}\) is represented by \(d\)-closed \((1,0)\)-forms, while \(\tildeH_{\Dol}^{0,1}\) is represented by forms \(\beta\) with \(\mu\beta=0\) and \(\bar\partial\beta=0\), modulo admissible \(\bar\partial\)-exact forms.

\vskip 12pt

Suppose $(X,J)$ is a compact almost complex manifold.
 One can construct a $J$-invariant Riemannian metric $g$ on $X$.
 Such a metric $g$ is called an almost Hermitian metric for $(X,J)$.
 This then in turn gives a $J$-compatible non-degenerate 2-form $F$ by $F(\cdot,\cdot)=g(J\cdot,\cdot)$,
 called the fundamental 2-form.
 Such a quadruple $(X,g,J,F)$ is called a compact almost Hermitian manifold.
\begin{lemma}(cf. \cite[Lemma 4.1]{Lin})\label{lem:kernel}
On a compact almost Hermitian four-manifold,
\[
\ker\big(\bar\partial:\Omega_J^{1,0}\to\Omega_J^{1,1}\big)
=
\ker\big(d:\Omega_J^{1,0}\to\Omega_{\C}^2\big).
\]
\end{lemma}

\begin{proof}
The complete proof has already appeared in \cite[Lemma 4.1]{Lin}. For the convenience of readers, we reproduce it here.

Let \(\alpha\in\Omega_J^{1,0}\) satisfy \(\bar\partial\alpha=0\). Then
\[
d\alpha=\partial\alpha+\bar\mu\alpha.
\]
Both summands are of type \((2,0)\) and \((0,2)\), hence self-dual in real dimension four. Therefore \(*d\alpha=d\alpha\), and
\[
\|d\alpha\|_{L^2}^2
=\int_X d\alpha\wedge *\overline{d\alpha}
=\int_X d\alpha\wedge d\bar\alpha
=\int_X d(\alpha\wedge d\bar\alpha)=0.
\]
Thus \(d\alpha=0\). The converse is immediate.
\end{proof}

\begin{lemma}\label{lem:constant}
Let \(f\) be a smooth complex-valued function on a compact connected almost complex manifold. If \(d(\partial f)=0\), then \(f\) is constant.
\end{lemma}

\begin{proof}
Write \(f=u+iv\). The \((1,1)\)-component of \(d(\partial f)=0\) gives
\(\bar\partial\partial f=0\). For a real function \(u\), the \((1,1)\)-component of \(d^2u=0\) implies that \(\bar\partial\partial u\) is purely imaginary. Hence
\[
\bar\partial\partial u=\bar\partial\partial v=0.
\]
Let \(\Lambda\) be contraction with a Hermitian fundamental form. The operator
\[
P(u)=i\Lambda(\bar\partial\partial u)
\]
is a real second-order elliptic operator with no zero-order term.
Its principal symbol at a nonzero real covector \(\xi\) is a positive multiple of \(|\xi|^2\).
By the strong maximum principle on a compact connected manifold, every solution of \(P(u)=0\) is constant.
Thus \(u\) and \(v\) are constant.
\end{proof}

\begin{lemma}\label{lem:finite-tilde}
Set \(V=\{\alpha\in\Omega_J^{1,0}(X):d\alpha=0\}\).
Then \(V\) represents \(\tildeH_{\Dol}^{1,0}(X,J)\), so
\[
\dim_{\C}V=\tilde h^{1,0}.
\]
 The natural map
\[
V\longrightarrow H_{\mathrm{dR}}^1(X;\C),\qquad \alpha\longmapsto[\alpha],
\]
is injective. In particular,
\[
\dim_{\C}V\le b_1(X)<\infty.
\]
\end{lemma}

\begin{proof}
If \([\alpha]=0\), then \(\alpha=df\) for a smooth complex function
\(f\). Since \(\alpha\) has type \((1,0)\), \(\bar\partial f=0\) and
\(\alpha=\partial f\). As \(\alpha\) is closed, \(d\partial f=0\).
Lemma \ref{lem:constant} gives that \(f\) is constant, hence
\(\alpha=0\).
\end{proof}

\begin{remark}
In \cite[Lemma 4.4]{Lin}, Lin proved the stronger inequality $b_1(X)\geq 2\tilde h^{1,0}$.
\end{remark}

\section{An Modified Cohomology Group and the Natural Map}

Define
\begin{equation}\label{}
\hat Z^{0,1}
=\left\{\beta\in\Omega^{0,1}:
\exists\alpha\in\Omega^{1,0}\ \text{with}\
(d(\alpha+\beta))^{2,0}=0=(d(\alpha+\beta))^{0,2}
\right\}.
\end{equation}
Equivalently, \(\beta\in\hat Z^{0,1}\) if it can be completed by a \((1,0)\)-form \(\alpha\) so that \(d(\alpha+\beta)\) has pure type \((1,1)\).
Set \cite[Definition 3.6]{Lin}
\[
\hatH^{0,1}(X,J)=\hat Z^{0,1}/\bar\partial C^\infty(X;\C),
\qquad
\hat h^{0,1}=\dim_{\C}\hatH^{0,1}
\]
when finite. If \(\beta=\bar\partial f\), choose \(\alpha=\partial f\). Then \(\alpha+\beta=df\) and \(d(\alpha+\beta)=0\), so
\[
\bar\partial C^\infty(X;\C)\subseteq\hat Z^{0,1}.
\]

Let \(\overline{\tildeH_{\Dol}^{1,0}}\) denote the conjugate complex vector space. If \(\alpha\) represents a class in \(\tildeH_{\Dol}^{1,0}\), then \(\bar\alpha\) represents a class in the conjugate space. By Lemma \ref{lem:kernel}, every class in \(\tildeH_{\Dol}^{1,0}\) is represented by a \(d\)-closed \((1,0)\)-form \(\alpha\). Then \(\alpha+\bar\alpha\) is a closed real one-form and \(\bar\alpha\in\hat Z^{0,1}\). Define the complex-linear map
\[
I:\overline{\tildeH_{\Dol}^{1,0}}\longrightarrow\hatH^{0,1},
\qquad
I([\bar\alpha])=[\bar\alpha].
\]
\begin{lemma}\label{lem:I-injective}
The map \(I\) is injective.
\end{lemma}

\begin{proof}
Suppose \(I([\bar\alpha])=0\). Then \(\bar\alpha=\bar\partial f\) for some smooth \(f\). Taking conjugates gives \(\alpha=\partial\bar f\). Since \(\alpha\) is \(d\)-closed,
\[
d(\partial\bar f)=0.
\]
By Lemma \ref{lem:constant}, \(f\) is constant, hence \(\alpha=0\).
\end{proof}
The proof of injectivity is actually implicit in the proof of \cite[Lemma 3.5]{Lin}.

\begin{corollary}\label{cor:iso}
If \(=\hat h^{0,1}<\infty\), then \(I\) is an isomorphism. In particular, \(I\) is surjective.
\end{corollary}

\begin{proof}
By Lemma \ref{lem:I-injective}, \(I\) is injective. Equality of finite dimensions implies surjectivity.
\end{proof}

There is a dimension inequalities \cite[Corollary 4.8]{Lin}
\[
\tilde h^{1,0}\leq\tilde h^{0,1}\leq\hat h^{0,1},
\]
with the convention that infinite dimensions are allowed. The first inequality comes from conjugation and Lemma \ref{lem:constant}. For the second inequality, consider the natural map
\[
i:\tildeH_{\Dol}^{0,1}\longrightarrow\hatH^{0,1},
\qquad
[\beta]\longmapsto[\beta].
\]
It is well-defined. Indeed, if \(\beta\) is a refined closed \((0,1)\)-form, then \(\mu\beta=0\) and \(\bar\partial\beta=0\), hence \(d\beta=\partial\beta\) is of type \((1,1)\), so \(\beta\in\hat Z^{0,1}\).
If \([\beta]\) maps to zero in \(\hatH^{0,1}\), then \(\beta=\bar\partial f\) for some smooth \(f\).
Thus, it is injective. The proof of injectivity is actually implicit in the proof of \cite[Lemma 3.5,Corollary 4.8]{Lin}.
 Since \(\beta\in\mathcal A_{\Dol}^{0,1}\), we have
\[
\mu f=0,\qquad \bar\mu f=0,\qquad
(\bar\partial+\mu)\bar\partial f=(\bar\partial+\mu)\beta=0.
\]
Thus \(f\in\mathcal A_{\Dol}^{0,0}\), so \(\beta=\bar\partial f\) is refined \(\bar\partial\)-exact and \([\beta]=0\) in \(\tildeH_{\Dol}^{0,1}\). Therefore the second inequality holds. If \(\tilde h^{1,0}=\hat h^{0,1}<\infty\), then all three dimensions are equal and \(I\) is surjective.

\section{A Sufficient Criterion for a Taming Symplectic Form}
We study a special case of the generalized $\partial\bar\partial$-lemma introduced in \cite[Theorem 1.2]{Lin}.
\begin{proposition}\label{prop:ddb}
Suppose \(I\) is surjective. If \(\gamma\) is a real one-form and \(d\gamma\) has type \((1,1)\), then there exists a real smooth function \(f\) such that
\[
d\gamma=2i\partial\bar\partial f.
\]
\end{proposition}

\begin{proof}
Write \(\gamma=\beta+\bar\beta\) with \(\beta=\gamma^{0,1}\).
Since \(d\gamma\) has no \((2,0)\)- or \((0,2)\)-component, \(\beta\in\hat Z^{0,1}\).
Surjectivity of \(I\) gives a \(d\)-closed \((1,0)\)-form \(\alpha\) and a smooth function \(f_0\) such that
\[
\beta=\bar\alpha+\bar\partial f_0.
\]
Then, we have
\[
\gamma=\beta+\bar\beta=\alpha+\bar\alpha+\bar\partial f_0+\partial\bar f_0.
\]
Write \(f_0=u+iv\). Then
\[
\bar\partial f_0+\partial\bar f_0=du+d^c v,
\qquad d^c v=i(\bar\partial v-\partial v).
\]
Since \(\alpha+\bar\alpha\) is closed,
\[
d\gamma=d(\bar\partial f_0+\partial\bar f_0)=dd^c v.
\]
The \((1,1)\)-component of \(dd^c v\) is \(2i\partial\bar\partial v\). Because \(d\gamma\) is already of type \((1,1)\), we obtain
\[
d\gamma=2i\partial\bar\partial v.
\]
Set \(f=v\).
\end{proof}

In \cite{Lin}, Lin established a stronger result:
 Any \(d\)-exact \((1,1)\)-form \(\psi\) can be written as
$
\psi=\partial\bar{\partial} f
$
for some function \(f\) if and only if
$
\tilde{h}^{1,0}=\tilde{h}^{0,1}
$
holds. Further details can be found in the proof of Theorem 2 in \cite{Lin}.
Here, we only need to consider the surjective case.
The above properties can be regarded as generalized \(\partial\bar{\partial}\)-lemma.
This generalized \(\partial\bar{\partial}\)-lemma is analogous to the classical \(\partial\bar{\partial}\)-lemma.
For a detailed investigation of the \(\partial\bar{\partial}\)-lemma and its implications for Bott-Chern cohomology, we refer the reader to \cite{AngellaTomassini2013}.

\vskip 12pt

Suppose that $(X,g,J,F)$ is an almost Hermitian four-manifold.
Let \(\Omega_{\R}^2\) denote the space of real smooth two-forms. The almost complex structure \(J\) acts on \(\Omega_{\R}^2\) by
\[
\alpha\longmapsto\alpha(J\cdot,J\cdot).
\]
This induces the decomposition
\begin{equation}
\Omega_{\R}^2=\Omega_J^+\oplus\Omega_J^-,
\qquad
\alpha=\alpha_J^++\alpha_J^-,
\end{equation}
and the bundle decomposition
\[
\Lambda_{\R}^2=\Lambda_J^+\oplus\Lambda_J^-.
\]
On the other hand,
the Hodge star operator $*:\Lambda_{\R}^2\to\Lambda_{\R}^2$ satisfies $*^2=1$ on two-forms, and we have
\begin{equation}
\Lambda_{\R}^2=\Lambda^+_g\oplus\Lambda^-_g,\qquad \Lambda^\pm_g=\{\alpha:*\alpha=\pm\alpha\}.
\end{equation}
This is the well-known self-dual, anti-self-dual decomposition.
There are the following relations between the decompositions
 on an almost Hermitian four-manifold:
 \begin{align}
 & {\Lambda}_J^+=\mathbb{R} F\oplus{\Lambda}_g^-,  \\
 & {\Lambda}_g^+=\mathbb{R} F\oplus{\Lambda}_J^-,  \\
 & {\Lambda}_J^+\cap{\Lambda}_g^+=\mathbb{R} F, \ \ \ \ {\Lambda}_J^-\cap{\Lambda}_g^-=\{0\}.
 \end{align}
Define
\[
D:\Omega_J^-(X)\longrightarrow\Omega_{\R}^3(X),
\qquad D\tau=d\tau.
\]
Let \(\nabla\) be the connection induced by the Levi-Civita connection of \(g\).
Define the Sobolev space of \(L^2\)-sections of \(\Lambda_J^-\) with first-order derivatives in \(L^2\)
\begin{equation}
W^{1,2}(X,\Lambda_J^-)
=
\left\{
\tau\in L^2(X,\Lambda_J^-):
\nabla\tau\in L^2\bigl(X,T^*X\otimes\Lambda_J^-\bigr)
\right\},
\end{equation}
equipped with the norm
\begin{equation}
\|\tau\|_{W^{1,2}}^2
=
\|\tau\|_{L^2}^2+\|\nabla\tau\|_{L^2}^2
=
\int_X
\left(
|\tau|_g^2+|\nabla\tau|_g^2
\right)dV_g .
\end{equation}
Define the \(L^2\)-space of real three-forms
\begin{equation}
L^2(X,\Lambda_{\mathbb R}^3)
=
\left\{
\eta:\eta\text{ is a measurable real three-form with }
\int_X|\eta|_g^2\,dV_g<\infty
\right\},
\end{equation}
with norm
\[
\|\eta\|_{L^2}^2
=
\int_X|\eta|_g^2\,dV_g .
\]
The operator \(D\tau=d\tau\) is then understood as the extension
\[
D:W^{1,2}(X,\Lambda_J^-)\longrightarrow L^2(X,\Lambda_{\mathbb R}^3).
\]

\begin{lemma}\label{lem:D-elliptic}
The operator \(D\) is injectively elliptic (principal symbol injective). Its extension
\[
D:W^{1,2}(X,\Lambda_J^-)\longrightarrow L^2(X,\Lambda_{\R}^3)
\]
has closed range.
\end{lemma}

\begin{proof}
The principal symbol at a nonzero real covector \(\xi\) is
\[
\sigma_D(\xi)(\tau)=\xi\wedge\tau.
\]
Since every \(J\)-anti-invariant two-form is self-dual on four-manifold, and $\tau$ is a nonzero form, we have
\[
\tau\wedge\tau=|\tau|^2\,dV>0.
\]
If \(\xi\wedge\tau=0\) for \(\xi\neq 0\), then \(\tau\) is decomposable, so \(\tau\wedge\tau=0\), forcing \(\tau=0\).
The principal symbol is injective, meaning that $D$ is injectively elliptic.

Consequently \(D^*D\) is elliptic, and the standard estimate on a compact manifold gives
\[
\|\tau\|_{W^{1,2}}\le C\big(\|D\tau\|_{L^2}+\|\tau\|_{L^2}\big).
\]
The kernel of \(D\) is finite-dimensional. On its \(L^2\)-orthogonal complement of the kernel, the zeroth-order term vanishes.
Otherwise, a sequence of unit \(L^2\)-norm with \(D\tau_n\to 0\) would converge, by the estimate and compactness of \(W^{1,2}\hookrightarrow L^2\), to a nonzero element of \(\ker D\) orthogonal to \(\ker D\). Thus
\[
\|\tau\|_{W^{1,2}}\le C'\|D\tau\|_{L^2}
\qquad
\text{for }
\tau\perp\ker D.
\]
If \(D\tau_n\) converges in \(L^2\), then the sequence of its projections onto \((\ker D)^\perp\) forms a Cauchy sequence in \(W^{1,2}\).
 The limit element in \(W^{1,2}\) satisfies \(D\tau = f\), where \(f\) is the given \(L^2\) limit. Therefore \(\operatorname{im}D\) is closed.
\end{proof}

 \begin{lemma}\label{claim:normal-equation}
Let \(G\in\Omega_{\R}^3(X)\) be a smooth real three-form. If
\[
\langle G,r\rangle_{L^2}=0
\]
for every smooth real three-form \(r\) with \(D^*r=0\), where \(D^*\)
denotes the formal \(L^2\) adjoint on smooth forms, then there exists
\(\tau\in\Omega_J^-(X)\) smooth with \(D\tau=G\).
\end{lemma}

\begin{proof}
The operator \(D^*D\) is second-order elliptic and formally
self-adjoint on \(\Lambda_J^-\), with
\[
\ker(D^*D)=\ker D,
\qquad
\langle D^*D\zeta,\zeta\rangle_{L^2}=\|D\zeta\|_{L^2}^2.
\]
For \(\zeta\in\ker D\) we have
\(\langle D^*G,\zeta\rangle_{L^2}=\langle G,D\zeta\rangle_{L^2}=0\).
By the Fredholm alternative \cite{DonaldsonKronheimer,Taylor} there is
\(\tau\in L^2\) solving \(D^*D\tau=D^*G\), and elliptic regularity
makes \(\tau\) smooth. Let \(r=G-D\tau\). Then \(D^*r=0\), so the
hypothesis gives \(\langle G,r\rangle_{L^2}=0\), while
\[
\langle D\tau,r\rangle_{L^2}=\langle\tau,D^*r\rangle_{L^2}=0.
\]
Hence
\[
\|r\|_{L^2}^2=\langle G-D\tau,r\rangle_{L^2}=0,
\]
so \(r=0\) and \(D\tau=G\).
\end{proof}

Let \(\pi_J^-\) be the pointwise projection onto \(\Lambda_J^-\). Every three-form can be uniquely written as \(*\gamma\) for some real one-form \(\gamma\). Since \(**\gamma=-\gamma\) in dimension four and \(d^*(*\gamma)=*d\gamma\),
\[
D^*(*\gamma)
=\pi_J^-\big(d^*(*\gamma)\big)
=\pi_J^-\big(*d\gamma\big)
=\pi_J^-\big(d\gamma\big).
\]
Thus
\begin{equation}
\ker D^*=\{\,*\gamma: d\gamma\ \text{has no }J\text{-anti-invariant component}\,\}.
\end{equation}
On a four-dimensional almost complex manifold, a real two-form has no \(J\)-anti-invariant component precisely when it is \(J\)-invariant, equivalently of type \((1,1)\). Hence
\[
\ker D^*=\{\,*\gamma: d\gamma\ \text{is a real }(1,1)\text{-form}\,\}.
\]

Suppose that $(X,g,J,F)$ is an almost Hermitian manifold.
A theorem of Gauduchon \cite{CTW,Gauduchon} states that every conformal class of $g$ on a compact almost Hermitian manifold contains a metric whose fundamental form satisfies
\[
\partial\bar\partial(\psi^{n-1})=0,
\]
where \(n\) is the complex dimension. In real dimension four, \(n=2\), this reduces to
\[
\partial\bar\partial \psi=0.
\]
Such a metric is called a Gauduchon metric.
Take \(*\gamma\in\ker D^*\). Then \(d\gamma\) is an exact real \((1,1)\)-form.
Then Proposition \ref{prop:ddb} gives \(d\gamma=2i\partial\bar{\partial} f\) for a real function \(f\).
Using Stokes' theorem and the Gauduchon condition,
\[
\langle d\psi,*\gamma\rangle_{L^2}
=\int_X d\psi\wedge *(*\gamma)
=-\int_X d\psi\wedge\gamma
=\int_X\psi\wedge d\gamma
\]
\[
=2i\int_X\psi\wedge\partial\bar{\partial} f
=2i\int_X f\,\partial\bar{\partial}\psi
=0.
\]
 Thus \(d\psi\) is orthogonal to \(\ker D^*\).
 By Lemma \ref{lem:D-elliptic}, \(D\) has closed range,
\[
\operatorname{im}D=(\ker D^*)^\perp.
\]
 There exists a weak solution \(\tau\) to the equation \(d\tau = -d\psi\), which is a \(J\)-anti-invariant two form.
 By Lemma \ref{claim:normal-equation},  elliptic regularity for \(D^*D\) upgrades \(\tau\) to a smooth form. Therefore
\[
\Omega=\psi+\tau
\]
is a smooth closed real two-form.
\begin{theorem}\label{thm:taming}
Let \((X,J)\) be a compact almost complex four-manifold. If the natural map
\[
I:\overline{\tildeH_{\Dol}^{1,0}}\longrightarrow\hatH^{0,1}
\]
is surjective, then \(X\) admits a \(J\)-taming symplectic form. In particular, the dimension condition
\[
\tilde h^{1,0}=\hat h^{0,1}<\infty
\]
is sufficient.
\end{theorem}

\begin{proof}
Assume that \(I\) is surjective. Then Proposition \ref{prop:ddb} holds. Choose the Gauduchon form \(\psi\) and the anti-invariant form \(\tau\) as above. For any real tangent vectors \(v,w\),
\[
\tau(Jv,Jw)=-\tau(v,w).
\]
Put \(w=Jv\). Since \(J(Jv)=-v\) and \(\tau\) is skew-symmetric,
\[
\tau(Jv,-v)=-\tau(v,Jv),
\qquad
\tau(Jv,-v)=\tau(v,Jv).
\]
Thus \(\tau(v,Jv)=0\). Hence for every nonzero \(v\),
\[
\Omega(v,Jv)=\psi(v,Jv)+\tau(v,Jv)=\psi(v,Jv)>0.
\]
Therefore \(\Omega\) is \(J\)-taming. Together with \(d\Omega=0\), this shows that \(\Omega\) is a symplectic form.
\end{proof}

\begin{remark}
In \cite{Lin}, Lin proved that if
$
\tilde{h}^{1,0}=\tilde{h}^{0,1}
$,
 then \(X\) admits a \(J\)-taming symplectic form.
 Further details can be found in the proof of Theorem 1 in \cite{Lin}.
 His conditions are weaker than ours here.
But, here, we only need to consider the surjective case.
\end{remark}

\section{Finite-Dimensionality of \(\hatH^{0,1}\) and Integrability}\label{Finite-Dimensionality}

Fix a \(J\)-Hermitian metric \(g\), and let \(F(v,w)=g(Jv,w)\) be its fundamental form.   Recall that, in dimension four,
\[
\Lambda_g^+=\R F\oplus\Lambda_J^-,
\qquad
\Lambda_J^+=\R F\oplus\Lambda_g^-.
\]
Consequently, a real two-form \(\eta\) is \(J\)-invariant if and only if its self-dual component is a multiple of \(F\).

Define
\[
d_g^+:\Omega_{\R}^1(X)\longrightarrow\Omega_g^+(X),
\qquad
d_g^+\gamma=\pi_g^+(d\gamma),
\]
where \(\pi_g^+\) is orthogonal projection onto self-dual two-forms. Let
\begin{equation}
\mathcal H_g^+=\{\sigma\in\Omega_g^+(X):d\sigma=0\}
\end{equation}
be the space of harmonic self-dual two-forms.

\begin{lemma}\label{lem:solvability}
(cf. \cite{Donaldson})
If a smooth self-dual two-form \(\eta\) satisfying
\[
\langle\eta,\sigma\rangle_{L^2}=0
\qquad\text{for all }\sigma\in\mathcal H_g^+,
\]
then there exists a smooth real one-form \(\gamma\) such that
\[
d_g^+\gamma=\eta.
\]
\end{lemma}

\begin{proof}
The formal adjoint of \(d_g^+\) is \(d^*\) restricted to \(\Omega_g^+\). If \(\sigma\) is self-dual, then
\[
d^*\sigma=-*d^*\sigma=-*d\sigma.
\]
Therefore
\[
\ker(d_g^+)^*=\mathcal H_g^+.
\]
Consider
\[
L=d_g^+(d_g^+)^*:\Omega_g^+\longrightarrow\Omega_g^+.
\]
This operator is elliptic. Indeed, for a nonzero form \(\xi\), the principal symbol of \(d_g^+\) is
\[
\sigma_\xi(d_g^+)(a)=\pi_g^+(\xi\wedge a).
\]
Choose an orthonormal coframe with \(\xi=|\xi|e^1\). The self-dual projections of
\(e^1\wedge e^2\), \(e^1\wedge e^3\), \(e^1\wedge e^4\) span \(\Lambda_g^+\). Hence \(\sigma_\xi(d_g^+)\) is surjective and \(L\) is elliptic. Moreover,
\[
\langle L\sigma,\sigma\rangle_{L^2}
=\|(d_g^+)^*\sigma\|_{L^2}^2,
\]
so \(\ker L=\mathcal H_g^+\). By the Fredholm alternative in \(L^2\), there exists a unique smooth solution \(\sigma\), orthogonal to \(\mathcal H_g^+\), such that
\[
L\sigma=\eta.
\]
Setting \(\gamma=(d_g^+)^*\sigma\) gives \(d_g^+\gamma=\eta\).
\end{proof}

For a smooth real-valued function \(f\), define
\[
d^c f=i(\bar\partial f-\partial f).
\]
Define the operator \(P\) by
\begin{equation}
Pf=\frac{\langle dd^c f,F\rangle_g}{|F|_g^2},
\end{equation}
i.e. \(Pf\) is the coefficient of \(F\) in the orthogonal projection of \(dd^c f\) onto \(\R F\). Define
\[
Qf=\pi_J^-(dd^c f).
\]
By the decomposition of two-forms,
\[
d_g^+(d^c f)=(Pf)F+Qf.
\]

\begin{lemma}\label{lem:P-elliptic}
The operator \(P\) is elliptic, and \(\ker P=\R\).
\end{lemma}

\begin{proof}
Since \(\mu\) and \(\bar\mu\) vanish on functions, the \((1,1)\)-component of \(dd^c f\) is
\[
(dd^c f)^{1,1}=i(\partial\bar\partial f-\bar\partial\partial f).
\]
The \((1,1)\)-component of \(d^2f=0\) gives
\(\partial\bar\partial f+\bar\partial\partial f=0\). Consequently,
\[
(dd^c f)^{1,1}=2i\partial\bar\partial f.
\]
Since \(F\) is of type \((1,1)\),
\[
Pf=\frac{2i\langle\partial\bar\partial f,F\rangle_g}{|F|_g^2}.
\]
Up to a constant factor, this is the canonical Laplacian of the almost Hermitian metric.
More precisely, in a local orthonormal frame adapted to \(J\),
\[
E_1,\ JE_1,\ E_2,\ JE_2,
\]
the principal part of \(P\) is
\[
c\bigl(E_1^2+(JE_1)^2+E_2^2+(JE_2)^2\bigr),
\qquad c>0,
\]
where \(E_i^2\) denotes the second-order derivative along \(E_i\). Hence \(P\) is a second-order elliptic operator with no zero-order term.
By the strong maximum principle, every smooth solution of \(Pf=0\) on a compact connected manifold is constant, that is,
\[
\ker P=\mathbb R.
\]
\end{proof}

\begin{lemma}\label{lem:Q-integrable}
The following conditions are equivalent:
\begin{enumerate}
\item \(Q=0\) as a differential operator;
\item \(J\) is integrable.
\end{enumerate}
Moreover, if \(J\) is nonintegrable, then \(Q\) has infinite-dimensional image.
\end{lemma}

\begin{proof}
Expanding \(dd^c f\), its \((2,0)\)-component is
\[
(dd^c f)^{2,0}=i\mu\bar\partial f-i\partial^2 f.
\]
The \((2,0)\)-component of \(d^2f=0\) gives
\(\partial^2 f+\mu\partial f=0\). Thus
\[
(dd^c f)^{2,0}=2i\mu\bar\partial f.
\]
Similarly,
\[
(dd^c f)^{0,2}=-2i\bar\mu\partial f.
\]
It follows that
\[
Qf=2i(\mu\bar\partial f-\bar\mu\partial f).
\]
Thus \(Q\) is a first-order differential operator. If \(J\) is integrable, then \(\mu=\bar\mu=0\), and therefore \(Q=0\). Conversely, suppose \(Q=0\). Comparing \((2,0)\)-components gives
\[
\mu\bar\partial f=0
\]
for every smooth real function \(f\).
Fix \(p\in X\). The map
\[
f\longmapsto df(p)
\]
is surjective. Hence, as \(f\) varies over all of \(C^\infty(X;\R)\), the \((0,1)\)-component \((df(p))^{0,1}\) ranges over all of \(\Lambda_J^{0,1}\). Indeed, for any \(\beta\in\Lambda_J^{0,1}\), the real covector
\[
\eta=\beta+\bar\beta
\]
is realized as \(df(p)\) for a suitable real smooth function \(f\), and
\[
\eta^{0,1}=\beta.
\]
Thus \((df(p))^{0,1}\) can be an arbitrary element of \(\Lambda_J^{0,1}\).
Since \(\mu\) is zero-order, this gives
\[
\mu|_{\Lambda_J^{0,1}}=0.
\]
This holds at every point. By conjugation,
\[
\bar\mu|_{\Lambda_J^{1,0}}=0.
\]
These are precisely the components of the Nijenhuis obstruction. Hence \(N_J=0\), and \(J\) is integrable.

Suppose \(J\) is nonintegrable. Then \(Q\) is nonzero on some nonempty open set \(U\subset X\). Choose pairwise disjoint coordinate balls \(U_n\subset U\) on which \(Q\) is nonzero. For each \(n\), choose \(f_n\in C_c^\infty(U_n;\R)\) such that \(Qf_n\neq0\). Since \(Q\) is a differential operator,
\[
\supp(Qf_n)\subset\supp(f_n)\subset U_n.
\]
The forms \(Qf_n\) have pairwise disjoint supports and are nonzero, hence linearly independent. Therefore \(\dim_{\R}\im Q=\infty\).
\end{proof}

Define
\[
\mathcal S=\left\{f\in C^\infty(X;\R):
\langle (Pf)F,\sigma\rangle_{L^2}=0
\ \text{for every }\sigma\in\mathcal H_g^+
\right\}.
\]
Since \(\mathcal H_g^+\) is finite-dimensional, \(\mathcal S\) has finite codimension in \(C^\infty(X;\R)\). More precisely,
\[
\operatorname{codim}\mathcal S\leq b^+(X):=\dim\mathcal H_g^+.
\]
For every \(f\in\mathcal S\), Lemma \ref{lem:solvability} gives a smooth real one-form \(\gamma_f\) such that
\[
d_g^+\gamma_f=(Pf)F.
\]
Choose \(\gamma_f\) by the linear solution operator of Lemma \ref{lem:solvability}. Since the self-dual part of \(d\gamma_f\) is a multiple of \(F\), the decomposition of two-forms gives
\[
d\gamma_f\in\Omega_J^+(X).
\]
 Write
\[
\gamma_f=\alpha_f+\beta_f,
\qquad
\alpha_f=\gamma_f^{1,0},\quad \beta_f=\gamma_f^{0,1}.
\]
Then \(\beta_f\in\hat Z^{0,1}\). We obtain a real-linear map
\[
\Phi:\mathcal S\longrightarrow\hatH^{0,1},
\qquad
\Phi(f)=[\beta_f].
\]

\begin{lemma}\label{lem:kerPhi}
\(\ker\Phi\subset\ker(Q|_{\mathcal S})\).
\end{lemma}

\begin{proof}
Let \(f\in\ker\Phi\). Then \([\beta_f]=0\) in \(\hatH^{0,1}\), so there exists a smooth complex-valued function \(h\) such that
\[
\beta_f=\bar\partial h.
\]
Write \(h=u+iv\), with \(u,v\) real-valued. Since \(\gamma_f\) is real,
\[
\alpha_f=\overline{\beta_f}=\partial\bar h.
\]
Consequently,
\[
\gamma_f=\bar\partial h+\partial\bar h
=du+i(\bar\partial v-\partial v)
=du+d^c v.
\]
Applying \(d\),
\[
d\gamma_f=dd^c v.
\]
Taking self-dual components gives
\[
d_g^+\gamma_f=(Pv)\psi+Qv.
\]
On the other hand, by construction,
\[
d_g^+\gamma_f=(Pf)\psi.
\]
Therefore
\[
(Pf)\psi=(Pv)\psi+Qv.
\]
Using the direct sum decomposition
\(\Lambda_g^+=\R\psi\oplus\Lambda_J^-\), we deduce
\[
Pf=Pv,\qquad Qv=0.
\]
By Lemma \ref{lem:P-elliptic}, \(P(f-v)=0\) implies that \(f-v\) is constant. Since \(Q\) vanishes on constants,
\[
Qf=Qv=0.
\]
Hence \(f\in\ker Q\).
\end{proof}

\begin{theorem}\label{thm:finite-integrability}
Let \((X,J)\) be a compact connected almost complex four-manifold. Then
\[
\dim_{\C}\hatH^{0,1}(X,J)<\infty
\quad\Longleftrightarrow\quad
J\ \text{is integrable}.
\]
In particular, if \(J\) is nonintegrable, then \(\dim_{\C}\hatH^{0,1}=\infty\).
\end{theorem}

\begin{proof}
Suppose \(\dim_{\C}\hatH^{0,1}<\infty\). Since
\(\Phi:\mathcal S\to\hatH^{0,1}\) is real-linear and its codomain has finite real dimension, the quotient
\[
\mathcal S/\ker\Phi
\]
is finite-dimensional. By Lemma \ref{lem:kerPhi},
\[
\ker\Phi\subset\ker(Q|_{\mathcal S}).
\]
Therefore \(Q|_{\mathcal S}\) descends to a well-defined linear map on
the finite-dimensional quotient, so
\[
\dim_{\R}Q(\mathcal S)<\infty.
\]
Since \(\mathcal S\) has finite codimension in \(C^\infty(X;\R)\), choose a finite-dimensional subspace \(W\) such that
\[
C^\infty(X;\R)=\mathcal S\oplus W.
\]
Then
\[
\im Q=Q(\mathcal S)+Q(W).
\]
Both summands are finite-dimensional, hence \(\dim_{\R}\im Q<\infty\).
By Lemma \ref{lem:Q-integrable}, \(J\) is integrable.

Conversely, suppose \(J\) is integrable. Then \(\mu=\bar\mu=0\). The condition
\(d(\alpha+\beta)\in\Omega^{1,1}\) is equivalent to
\[
\partial\alpha=0,\qquad \bar\partial\beta=0.
\]
For every \(\bar\partial\)-closed \((0,1)\)-form \(\beta\), one can choose \(\alpha=0\). Hence
\[
\hat Z^{0,1}=\ker\big(\bar\partial:\Omega_J^{0,1}\to\Omega_J^{0,2}\big).
\]
Thus
\[
\hatH^{0,1}=H_{\bar\partial}^{0,1}(X),
\]
which is finite-dimensional by classical Dolbeault theory.
\end{proof}

\begin{theorem}\label{thm:Kaehler}
Let \((X,J)\) be a compact connected almost complex four-manifold. The following conditions are equivalent:
\begin{enumerate}
\item The natural map \(I:\overline{\tildeH_{\Dol}^{1,0}}\to\hatH^{0,1}\) is surjective.
\item \(\tilde h^{1,0}=\hat h^{0,1}<\infty\).
\item \(J\) is integrable and \((X,J)\) admits a K\"{a}hler metric.
\end{enumerate}
\end{theorem}

\begin{proof}
(1) $\Rightarrow$ (2)
If \(I\) is surjective, then \(\hatH^{0,1}\) is a quotient of the finite-dimensional space \(\overline{\tildeH_{\Dol}^{1,0}}\), so it is finite-dimensional.
Since \(I\) is also injective by Lemma \ref{lem:I-injective}, it is an isomorphism, and therefore
\[
\tilde h^{1,0}=\hat h^{0,1}<\infty.
\]

(2) $\Rightarrow$ (1) This is Corollary \ref{cor:iso}.

(2) $\Rightarrow$ (3) By Theorem \ref{thm:finite-integrability}, \(J\) is integrable. Let \(\gamma\in\Omega_{\R}^1(X)\) be a closed real one-form. Since \(d\gamma=0\), choosing \(\alpha=\gamma^{1,0}\) gives
\[
\beta=\gamma^{0,1}\in\hat Z^{0,1}.
\]
By surjectivity of \(I\), there exist a \(d\)-closed \((1,0)\)-form \(\alpha\) and a smooth complex-valued function \(f=u+iv\) such that
\[
\gamma^{0,1}=\bar\alpha+\bar\partial f.
\]
Taking conjugates and adding,
\[
\gamma=\alpha+\bar\alpha+du+d^c v.
\]
Applying \(d\) gives
\[
dd^c v=0.
\]
In particular, \(Pv=0\). Lemma \ref{lem:P-elliptic} implies that \(v\) is constant. Hence
\[
\gamma=\alpha+\bar\alpha+du.
\]
Consequently, \([\gamma]=[\alpha+\bar\alpha]\) in \(H_{\mathrm{dR}}^1(X;\R)\).

Define
\[
\Psi:(\tildeH_{\Dol}^{1,0})_{\R}\longrightarrow H_{\mathrm{dR}}^1(X;\R),
\qquad
\Psi(\alpha)=[\alpha+\bar\alpha],
\]
where the subscript \((\tildeH_{\Dol}^{1,0})_{\R}\) means that the complex vector space is regarded as a real vector space. The preceding argument proves that \(\Psi\) is surjective.

If \(\Psi(\alpha)=0\), then there exists a smooth real function \(u\) such that
\[
\alpha+\bar\alpha=du.
\]
Comparing \((1,0)\)-components gives \(\alpha=\partial u\). Since \(d\alpha=0\), we get \(d(\partial u)=0\).
Lemma \ref{lem:constant} implies that \(u\) is constant, hence \(\alpha=0\). Thus \(\Psi\) is an isomorphism of real vector spaces, and
\[
b_1(X)=2\tilde h^{1,0}.
\]
In particular, \(b_1(X)\) is even.

We have already shown that \(J\) is integrable. Thus \((X,J)\) is a compact complex surface with even first Betti number.
The Kodaira characterization of compact K\"{a}hler surfaces \cite{Kodaira}, with direct proofs by Buchdahl \cite{Buchdahl} and Lamari \cite{Lamari}, implies that \((X,J)\) admits a K\"{a}hler metric.
This proves (2)\(\Rightarrow\)(3).

(3)\(\Rightarrow\)(2) Since \(J\) is integrable, the refined Dolbeault groups reduce to the ordinary Dolbeault groups, and
\[
\hatH^{0,1}=H_{\bar\partial}^{0,1}.
\]
By Hodge symmetry on a compact K\"{a}hler surface,
\[
h^{1,0}=h^{0,1}.
\]
Consequently,
\[
\tilde h^{1,0}=\hat h^{0,1}<\infty.
\]
This proves (3)\(\Rightarrow\)(2).
\end{proof}

\begin{corollary}\label{cor:b1}
Under any of the equivalent conditions of Theorem \ref{thm:Kaehler},
\[
b_1(X)=2\tilde h^{1,0}=2\hat h^{0,1}.
\]
\end{corollary}

\section{The Generalized \(\partial\bar\partial\)-Property}

\begin{theorem}\label{thm:ddb-integrable}
Let \((X,J)\) be a compact connected almost complex four-manifold. Suppose that every exact real \((1,1)\)-form \(\eta\) can be written as
\[
\eta=2i\partial\bar\partial f
\]
for some smooth real function \(f\). Then \(J\) is integrable.
\end{theorem}

\begin{proof}
Recall the notation \(P,Q,\mathcal S\) from Section \ref{Finite-Dimensionality}.
For any \(f\in\mathcal S\), choose a real one-form \(\gamma_f\) such that
\[
d_g^+\gamma_f=(Pf)F.
\]
As before, \(d\gamma_f\in\Omega_J^{1,1}\). By hypothesis, there exists a real smooth function \(k\) such that
\[
d\gamma_f=2i\partial\bar\partial k.
\]
We know that
\[
(dd^c k)^{1,1}=2i\partial\bar\partial k.
\]
Consequently,
\[
\zeta=dd^c k-d\gamma_f
\]
is \(J\)-anti-invariant. Notice that \(\zeta\) is exact
\[
\zeta=d(d^c k-\gamma_f).
\]
Every real \(J\)-anti-invariant two-form on an almost Hermitian four-manifold is self-dual. Therefore
\[
\int_X\zeta\wedge\zeta=\|\zeta\|_{L^2}^2.
\]
On the other hand, by Stokes' theorem,
\[
\int_X\zeta\wedge\zeta
=\int_X d\big((d^c k-\gamma_f)\wedge\zeta\big)=0.
\]
Thus \(\zeta=0\), and hence
\[
dd^c k=d\gamma_f.
\]
Taking self-dual components gives
\[
(Pk)F+Qk=(Pf)F.
\]
Comparing the two summands, we obtain
\[
Pk=Pf,\qquad Qk=0.
\]
The maximum principle implies that \(k-f\) is constant. Consequently,
\[
Qf=Qk=0.
\]
We have shown that \(\mathcal S\subset\ker Q\). Since \(\mathcal S\) has finite codimension, \(Q\) must have finite-dimensional image.
By Lemma \ref{lem:Q-integrable},  \(J\) is integrable.
\end{proof}

\begin{corollary}\label{cor:all-equivalent}
On a compact connected almost complex four-manifold, the following conditions are equivalent:
\begin{enumerate}
\item \(I\) is surjective;
\item \(\tilde h^{1,0}=\hat h^{0,1}<\infty\);
\item every exact real \((1,1)\)-form is \(2i\partial\bar\partial\)-exact;
\item \((X,J)\) is K\"{a}hler.
\end{enumerate}
\end{corollary}

\begin{proof}
The equivalence of (1), (2), and (4) is Theorem \ref{thm:Kaehler}.
The implication (3)\(\Rightarrow\)(4) follows from Theorem \ref{thm:ddb-integrable} together with the standard characterization of compact K\"{a}hler surfaces. The implication (4)\(\Rightarrow\)(3) is the classical \(\partial\bar\partial\)-lemma on compact K\"{a}hler manifolds.
\end{proof}

\section{A Criterion Without Forcing Integrability}

Let \(F\) be the fundamental form of a \(J\)-Hermitian metric. Define
\[
\mathcal E_J^{1,1}=d\Omega_{\R}^1(X)\cap\Omega_J^{1,1}(X),
\]
the space of exact real \((1,1)\)-forms.
The following equivalence is an explicit construction of
the trace construction of \cite[Propositions 2.1 and 3.1]{DZ}.
\begin{proposition}\label{prop:nonintegrable}
There exists a real \(J\)-anti-invariant two-form \(\tau\) such that \(\Omega=F+\tau\) is closed if and only if
\[
\int_XF\wedge\eta=0
\qquad\text{for every }\eta\in\mathcal E_J^{1,1}.
\]
In this case \(\Omega=F+\tau\) is a \(J\)-taming symplectic form.
\end{proposition}

\begin{proof}
Suppose first that \(d(F+\tau)=0\), with \(\tau\in\Omega_J^-\). Let \(\eta=d\gamma\in\mathcal E_J^{1,1}\). Then
\[
\int_XF\wedge\eta
=\int_X(\Omega-\tau)\wedge d\gamma
=\int_X\Omega\wedge d\gamma-\int_X\tau\wedge d\gamma.
\]
The first integral vanishes by Stokes' theorem since \(\Omega\) is closed. The second vanishes pointwise because \(\tau\) is \(J\)-anti-invariant and \(d\gamma\) is \(J\)-invariant.
Hence \(\int_XF\wedge\eta=0\).

Conversely, suppose \(\int_XF\wedge\eta=0\) for every \(\eta\in\mathcal E_J^{1,1}\). For \(*\gamma\in\ker D^*\), the form \(d\gamma\) is exact of type \((1,1)\). Therefore
\[
\langle dF,*\gamma\rangle_{L^2}
=-\int_X dF\wedge\gamma
=\int_XF\wedge d\gamma
=0.
\]
Thus \(dF\) is orthogonal to \(\ker D^*\). The  argument in the proof of Theorem \ref{thm:taming} then produces a smooth \(\tau\in\Omega_J^-\) with
\[
D\tau=-dF.
\]
Hence \(\Omega=F+\tau\) is closed. As in the proof of Theorem \ref{thm:taming}, \(\tau(v,Jv)=0\), so
\[
\Omega(v,Jv)=F(v,Jv)>0
\]
for every nonzero \(v\). Therefore \(\Omega\) is \(J\)-taming.
\end{proof}

\begin{remark}
The criterion in Proposition \ref{prop:nonintegrable} does not force integrability.
For example, if \(F\) is an almost K\"{a}hler form, then \(dF=0\) and the condition \(\int_XF\wedge\eta=0\) is automatic. Finding a useful cohomological or geometric condition that implies \(\int_XF\wedge\eta=0\) without forcing integrability is a promising direction for further research.
\end{remark}

\section*{Data Availability}
No data were used for the research described in this article.

\section*{Conflict of Interest}
The authors declare that they have no conflict of interest.

\section*{ AI disclaimer}
AI was used for explorations and grammar checking.

\vskip 24pt

  \noindent Qiang Tan\\
 School of Mathematical Sciences,
  Jiangsu University, Zhenjiang, Jiangsu 212013, China\\
 e-mail: tanqiang@ujs.edu.cn\\

   \vskip 6pt

  \noindent Zuyi Zhang\\
   Beijing International Center for Mathematical Research, Peking University, Beijing, 100871, China\\
   e-mail: zhangzuyi1993@pku.edu.cn

\end{document}